\documentclass[11pt,a4paper]{article}
\usepackage[T1]{fontenc}
\usepackage{lmodern,amsmath,amssymb,amsthm,microtype,tikz,booktabs}
\usepackage[margin=25mm,headheight=14pt]{geometry}
\usetikzlibrary{arrows.meta,calc}
\definecolor{ink}{HTML}{193A50}
\definecolor{teal}{HTML}{287C79}
\definecolor{rust}{HTML}{B04D2E}
\definecolor{sand}{HTML}{B5A58A}
\usepackage[colorlinks=true,linkcolor=ink,citecolor=teal,urlcolor=teal]{hyperref}
\hypersetup{pdfauthor={Abdulla Buklla},pdftitle={A three-dimensional noncontractible Peano continuum with trivial homotopy groups}}
\tikzset{edge/.style={draw=ink,line width=.8pt},arr/.style={-{Stealth[length=2mm]},draw=ink,thick},every node/.style={font=\small}}
\newtheorem{theorem}{Theorem}[section]
\newtheorem{lemma}[theorem]{Lemma}
\newtheorem{corollary}[theorem]{Corollary}
\newtheorem{proposition}[theorem]{Proposition}
\newcommand{\id}{\operatorname{id}}
\newcommand{\Z}{\mathbb Z}
\newcommand{\U}{\mathcal U}
\newcommand{\V}{\mathcal V}

\newcommand{\E}{\mathbb E}
\newcommand{\figcap}[1]{\par\smallskip\refstepcounter{figure}\noindent\begin{minipage}{\linewidth}\small\raggedright\textcolor{ink}{\textbf{Figure \thefigure.}} #1 \emph{TikZ code prepared with ChatGPT.}\end{minipage}\par\medskip}
\newcommand{\step}[1]{\par\medskip\noindent\textbf{#1.}\enspace}
\allowdisplaybreaks[1]
\newcommand{\AuthorAddress}{Faculty of Natural Sciences and Mathematics, University of Tetova,\\ Str. Ilinden nn, 1200 Tetovo, Republic of North Macedonia}
\newcommand{\AuthorEmail}{abdulla.buklla@unite.edu.mk}
\newcommand{\FundingStatement}{This research did not receive any specific grant from funding agencies in the public, commercial, or not-for-profit sectors.}
\newcommand{\backheading}[1]{\par\smallskip\noindent{\normalsize\bfseries #1\par}\nobreak\noindent}
\begin{document}
\begin{center}
{\LARGE\bfseries A three-dimensional noncontractible Peano continuum with trivial homotopy groups\par}
\vspace{1em}
{\large Abdulla Buklla\textsuperscript{a,*}\par}
\smallskip
{\small\textsuperscript{a}\AuthorAddress\par}
{\small\textsuperscript{*}Corresponding author. \texttt{\AuthorEmail}\par} {\small ORCID \href{https://orcid.org/0000-0003-3151-3274}{0000-0003-3151-3274}\par}
\end{center}
\begin{abstract}
We construct a three-dimensional noncontractible Peano continuum with trivial homotopy groups. We attach cones along the coordinate axes of the product of the Hawaiian earring and an acyclic finite polyhedron. A finite open cover detects the obstruction to contractibility. The resulting continuum is a Dold space whose identity map is a uniform limit of retractions onto contractible finite polyhedra. We prove that three is the least possible dimension for such a counterexample within this construction.
\end{abstract}

\section{Introduction}
A \emph{Peano continuum} is a nonempty compact, connected, locally connected metric space. A space $Y$ is \emph{weakly contractible} if it is path connected and $\pi_n(Y)=0$ for every $n\ge1$. We use covering dimension throughout.

Karimov and Repov\v{s} asked whether a weakly contractible Peano continuum can be finite-dimensional and noncontractible \cite[Problem~5.1]{KR}. Theorem~\ref{main} answers Problem~5.1 affirmatively.

Karimov and Kawamura constructed a cell-like, noncontractible $\mathrm{LC}^{\infty}$ continuum with trivial homotopy groups \cite{KK}. Their example is necessarily infinite-dimensional. Indeed, a finite-dimensional metrizable compactum that is $\mathrm{LC}^{\infty}$ is an absolute neighborhood retract by Kuratowski's theorem \cite{Kur}. By Milnor's theorem \cite[Theorem~1]{Milnor}, every separable metrizable ANR has the homotopy type of a CW complex. Whitehead's theorem \cite[\S4.1]{H} would then imply contractibility.

\begin{theorem}\label{main}
There exists a three-dimensional, weakly contractible, noncontractible Peano continuum $X$. It is a Dold space and admits retractions $R_N:X\to X$ onto contractible finite polyhedra such that, for every finite open cover $\U$ of $X$, all sufficiently large $N$ satisfy
\[
 \text{for every }z\in X\text{ there is }U\in\U\text{ with }\{z,R_N(z)\}\subset U .
\]
\end{theorem}

Consequently, weakly homotopy equivalent finite-dimensional Peano continua need not be homotopy equivalent: the map from $X$ to a point is a weak homotopy equivalence but not a homotopy equivalence.

Let $\E$ be the Hawaiian earring. Every neighborhood of its common point $p$ contains a circle $C_n$ that is a retract of $\E$. If the inclusion of this neighborhood were nullhomotopic, restricting the homotopy to $C_n$ and composing with the retraction would contract the circle.

We attach cones to the coordinate axes of $\E\times Q$, where $Q$ is a connected two-dimensional finite polyhedron. The small circles in $\E$ allow us to recover a contraction of $Q$ from any contraction of the resulting space. On the other hand, the vanishing of the reduced homology of $Q$ suffices for weak contractibility.

Sections~\ref{construction}--\ref{example} prove Theorem~\ref{main}. Sections~\ref{factor} and~\ref{dim} establish the dimension bound for this construction.

\section{Cones on the coordinate axes}\label{construction}
We use singular homology with integer coefficients. A nonempty space is \emph{acyclic} if all its reduced homology groups vanish. A subset $V$ of a space $P$ is \emph{contractible in $P$} if the inclusion $V\hookrightarrow P$ is nullhomotopic.

For a compact metric space $P$ write $CP=(P\times I)/(P\times\{1\})$, where $I=[0,1]$. Identify $P$ with the base at height zero. Given pointed Peano continua $(P,p)$ and $(Q,q)$, put
\[
 X(P,Q)=(P\times Q)\cup_{P\times\{q\}} CP
                       \cup_{\{p\}\times Q} CQ .
\]
More precisely, identify $[x,0]\in CP$ with $(x,q)$ and $[y,0]\in CQ$ with $(p,y)$. No other identifications are made. The vertices $a$ of $CP$ and $b$ of $CQ$ are distinct (Fig.~1).

\par\noindent\begin{minipage}{\linewidth}\begin{center}
\begin{tikzpicture}[scale=.78]
\coordinate (O) at (0,0);\coordinate (R) at (5,-.95);\coordinate (S) at (3,2.05);
\coordinate (T) at (8,1.1);\coordinate (A) at (1.3,-3.05);\coordinate (B) at (-2.8,2.05);
\filldraw[fill=ink!7,edge] (O)--(R)--(T)--(S)--cycle;
\foreach \t in {.22,.44,.66,.88}{
\draw[ink!24] ($(O)!\t!(R)$)--($(S)!\t!(T)$);
\draw[ink!24] ($(O)!\t!(S)$)--($(R)!\t!(T)$);}
\filldraw[fill=teal!15,edge] (A)--(O)--(R)--cycle;
\filldraw[fill=rust!12,edge] (B)--(O)--(S)--cycle;
\foreach \t in {.25,.5,.75}{
\draw[teal!60] (A)--($(O)!\t!(R)$);
\draw[rust!55] (B)--($(O)!\t!(S)$);}
\draw[teal,very thick] (O)--(R) node[midway,above,sloped,fill=white,inner sep=1pt] {$P\times\{q\}$};
\draw[rust,very thick] (O)--(S) node[midway,above,sloped,fill=white,inner sep=1pt] {$\{p\}\times Q$};
\node[fill=white,inner sep=3pt] at (4.5,.78) {$P\times Q$};
\node[fill=teal!8] at (2.05,-1.61) {$CP$};
\node[fill=rust!6] at (-.66,1.46) {$CQ$};
\fill[ink] (O) circle(2pt) node[left=3pt] {$(p,q)$};
\fill[ink] (A) circle(2pt) node[below] {$a$};
\fill[ink] (B) circle(2pt) node[left] {$b$};
\end{tikzpicture}
\end{center}
\figcap{The cones attach along $P\times\{q\}$ and $\{p\}\times Q$. Their bases meet only at $(p,q)$.}\end{minipage}\par\medskip

The adjunction above is compact metrizable, since it is the quotient by a closed equivalence relation on a compact metric space. Each of the three pieces is a Peano continuum by the Hahn--Mazurkiewicz theorem. Their union is a continuous image of an interval, by traversing the pieces successively and returning each time to $(p,q)$. Thus $X(P,Q)$ is a Peano continuum. In particular, both factors and $X(P,Q)$ are locally path connected and path connected.

For the Hawaiian earring we use the planar model
\[
 \E=\bigcup_{n\ge1}C_n,\qquad
 C_n=\{(s,t)\in\mathbb R^2:(s-1/n)^2+t^2=1/n^2\},\qquad p=(0,0).
\]
Every neighborhood $V$ of $p$ contains some $C_n$, since $C_n\subset B(p,3/n)$. Collapsing the other circles to $p$ gives a retraction $\E\to C_n$. If $V\hookrightarrow\E$ were nullhomotopic, the composite
$C_n\hookrightarrow V\hookrightarrow\E\to C_n$ would be nullhomotopic. But this composite is the identity of $C_n$.

For $P=\E$ we shall prove the implications
\[
\begin{aligned}
 Q\text{ noncontractible}&\ \Longrightarrow\ X(\E,Q)\text{ noncontractible},\\
 Q\text{ acyclic}&\ \Longrightarrow\ X(\E,Q)\text{ weakly contractible}.
\end{aligned}
\]
The first follows by contraposition from Proposition~\ref{obstruction}. The second follows from the homology calculation in Section~\ref{calc}. In Section~\ref{example} we choose $Q$ satisfying both hypotheses.

\section{A finite-cover obstruction to contractibility}\label{obssec}
The cone $CQ$ contracts the slice $\{p\}\times Q$ to $b$ inside $X(P,Q)$. This alone tells us nothing about contracting $Q$ inside itself. We show that a contraction of the whole space gives such a contraction of $Q$ if the first factor has the following local property.

\begin{proposition}\label{obstruction}
Suppose there is a point $x_0\in P$ such that no neighborhood of $x_0$ is contractible in $P$. If $X(P,Q)$ is contractible, then $Q$ is contractible.
\end{proposition}

The base points $p,q$ determine where the cones are attached. The point $x_0$ determines which slice $\{x_0\}\times Q$ we follow. It may differ from $p$. For $P=\E$ we take $x_0=p$ by Section~\ref{construction}.

\step{The two projections}
Write $X=X(P,Q)$. We extend the two coordinate projections to
\[
 r:X\setminus\{a\}\longrightarrow P,\qquad
 \rho:X\setminus\{b\}\longrightarrow Q.
\]
Table~1 gives both maps on their domains.
\begin{center}
\textbf{Table 1.} Extensions of the coordinate projections.\par\smallskip
\begin{tabular}{@{}lll@{}}
\toprule
Point $z$ & $r(z)\in P$ & $\rho(z)\in Q$\\
\midrule
$(x,y)\in P\times Q$ & $x$ & $y$\\
$[x,s]\in CP$, $s<1$ & $x$ & $q$\\
$[y,s]\in CQ$, $s<1$ & $p$ & $y$\\
Vertex $a$ of $CP$ & undefined & $q$\\
Vertex $b$ of $CQ$ & $p$ & undefined\\
\bottomrule
\end{tabular}
\end{center}
At height zero the formulas give $(r,\rho)=(x,q)$ on the base of $CP$ and $(r,\rho)=(p,y)$ on the base of $CQ$, as required by the identifications. Thus $r$ is continuous on $X\setminus\{a\}$ and $\rho$ on $X\setminus\{b\}$ by closed pasting.

Let $u,v:X\to I$ be the heights on $CP,CQ$, respectively, extended by zero elsewhere. The three open sets in Fig.~2 cover $X$.
\[
 U_0=\{u<3/4,\ v<3/4\},\qquad U_a=\{u>1/2\},\qquad U_b=\{v>1/2\}.
\]
\par\noindent\begin{minipage}{\linewidth}\begin{center}
\begin{tikzpicture}[scale=.78]
\coordinate (O) at (0,0);\coordinate (R) at (5,-.95);\coordinate (S) at (3,2.05);
\coordinate (T) at (8,1.1);\coordinate (A) at (1.3,-3.05);\coordinate (B) at (-2.8,2.05);
\filldraw[fill=ink!7,edge] (O)--(R)--(T)--(S)--cycle;
\foreach \t in {.22,.44,.66,.88}{
\draw[ink!24] ($(O)!\t!(R)$)--($(S)!\t!(T)$);
\draw[ink!24] ($(O)!\t!(S)$)--($(R)!\t!(T)$);}
\filldraw[fill=teal!15,edge] (A)--(O)--(R)--cycle;
\filldraw[fill=rust!12,edge] (B)--(O)--(S)--cycle;

\foreach \V/\D/\C in {A/R/teal,B/S/rust}{
\fill[ink!7] (O)--(\D)--(\V)--cycle;
\fill[\C!42] ($(O)!.5!(\V)$)--($(\D)!.5!(\V)$)--(\V)--cycle;
\fill[sand!45] ($(O)!.5!(\V)$)--($(\D)!.5!(\V)$)--($(\D)!.75!(\V)$)--($(O)!.75!(\V)$)--cycle;
\draw[edge] (O)--(\V)--(\D)--cycle;
\draw[\C,densely dashed,thick] ($(O)!.5!(\V)$)--($(\D)!.5!(\V)$);
\draw[ink,densely dashed,thick] ($(O)!.75!(\V)$)--($(\D)!.75!(\V)$);}
\foreach \t in {.25,.5,.75}{
\draw[teal!60] (A)--($(O)!\t!(R)$);
\draw[rust!55] (B)--($(O)!\t!(S)$);}
\draw[teal,very thick] (O)--(R) node[midway,above,sloped,fill=white,inner sep=1pt] {$P\times\{q\}$};
\draw[rust,very thick] (O)--(S) node[midway,above,sloped,fill=white,inner sep=1pt] {$\{p\}\times Q$};
\node[fill=white,inner sep=3pt] at (4.5,.78) {$P\times Q$};
\node[fill=teal!8] at (2.35,-1.28) {$CP$};
\node[fill=rust!6] at (-.24,1.47) {$CQ$};
\fill[ink] (O) circle(2pt) node[left=3pt] {$(p,q)$};
\fill[ink] (A) circle(2pt) node[below] {$a$};
\fill[ink] (B) circle(2pt) node[left] {$b$};

\draw[teal] (1.48,-2.65)--(3.2,-2.65) node[right] {$U_a$};
\draw[rust] (-2.24,1.88)--(-2.24,.85) node[below] {$U_b$};
\draw[ink] (6,.62)--(7.3,-.55) node[right] {$U_0$};
\end{tikzpicture}\par\smallskip
\begin{tikzpicture}[x=5.8cm,y=.63cm]
\foreach \x in {-.75,.5}{\fill[sand!20] (\x,-.04) rectangle ++(.25,3.23);}
\draw[edge](-1,0)--(1,0);
\foreach \x/\l in {-1/{a},-.75/{-\frac34},-.5/{-\frac12},0/{0},.5/{\frac12},.75/{\frac34},1/{b}}{\draw[ink](\x,.07)--(\x,-.08)node[below]{$\l$};}
\draw[teal,line width=3pt](-1,2.45)--(-.5,2.45)node[midway,above]{$U_a$};
\draw[ink,line width=3pt](-.75,1.55)--(.75,1.55)node[midway,above]{$U_0$};
\draw[rust,line width=3pt](.5,.65)--(1,.65)node[pos=.79,above]{$U_b$};
\foreach \x/\y/\c in {-.5/2.45/teal,-.75/1.55/ink,.75/1.55/ink,.5/.65/rust}{\draw[\c,thick,fill=white](\x,\y)circle(2.5pt);}
\fill[teal](-1,2.45)circle(2.5pt);\fill[rust](1,.65)circle(2.5pt);
\node[ink,right] at (1.03,0){$v-u$};
\end{tikzpicture}
\end{center}
\figcap{Both projections are defined on $U_0$. On $U_a$, $\rho=q$. On $U_b$, $r=p$.}\end{minipage}\par\medskip

To see the idea, follow one slice $\{x_0\}\times Q$ as $X$ contracts to $a$.
Why not simply project its motion back to $Q$ by $\rho$? Each point
$(x_0,y)$ would start at $y$ and end at $\rho(a)=q$. The difficulty is
that the point may pass through $b$, where $\rho$ is undefined. We could
use $q$ instead, but where can we switch to $q$ without losing continuity?
The key is to watch what happens to a small neighborhood of $x_0$
in $P$ as it moves along with $(x_0,y)$.

\begin{proof}
Suppose $X$ is contractible. Choose a contraction $H:X\times I\to X$ ending at $a$, appending a path of constant maps if necessary. Write $H_t(z)=H(z,t)$.

\step{Choosing one neighborhood of $x_0$}
Consider the continuous map
\[
 \Phi:P\times(Q\times I)\longrightarrow X,\qquad
 \Phi(x,(y,t))=H_t(x,y).
\]
For each $(y,t)\in Q\times I$, choose $L_{y,t}\in\{U_0,U_a,U_b\}$ containing $H_t(x_0,y)$. The open set $\Phi^{-1}(L_{y,t})$ contains a product of open neighborhoods
\[
 x_0\in V_{y,t}\subseteq P,\qquad (y,t)\in W_{y,t}\subseteq Q\times I,
 \qquad V_{y,t}\times W_{y,t}\subseteq\Phi^{-1}(L_{y,t}).
\]
Since $Q\times I$ is locally path connected, we may shrink $W_{y,t}$ about $(y,t)$ to make it path connected.

The sets $W_{y,t}$ cover the compact space $Q\times I$. Choose a finite subcover $W_1,\ldots,W_m$ and denote the corresponding sets by $V_i$ and $L_i$. Thus
\[
 Q\times I=\bigcup_{i=1}^m W_i,\qquad
 V:=\bigcap_{i=1}^m V_i\quad\text{is an open neighborhood of }x_0.
\]
For each $i$ we have $V\times W_i\subseteq V_i\times W_i\subseteq\Phi^{-1}(L_i)$. Equivalently,
\[
 (z,s)\in W_i\quad\Longrightarrow\quad H_s(V\times\{z\})\subseteq L_i.
\]
The same $V$ works for every $i$, although $L_i$ may vary. By hypothesis the inclusion $V\hookrightarrow P$ is \emph{essential}, that is, it is not nullhomotopic.

\step{When to use the second projection}
Whenever $H_t(V\times\{y\})\subseteq U_0$, both projections are defined on the image of this slice. Use the first to form
\[
 f_{y,t}:V\longrightarrow P,\qquad f_{y,t}(x)=r(H_t(x,y)).
\]
The common domain $V$ lets us compare these maps as $(y,t)$ varies. Near $b$, the first projection is constant at $p$, so there $f_{y,t}$ cannot be essential. This gives a way to stop using $\rho$ before reaching $b$.

We adapt the idea of Eda, Karimov and Repov\v{s} \cite[\S4]{Snake} of using a homotopy-theoretic condition to determine when to follow a projection and when to use the base point.
Define $G:Q\times I\to Q$ by
\[
 G(y,t)=\begin{cases}
 \rho(H_t(x_0,y)),&\text{if }H_t(V\times\{y\})\subseteq U_0
                    \text{ and } f_{y,t}\text{ is essential},\\
 q,&\text{otherwise}.
 \end{cases}\tag{1}\label{contraction}
\]

We now show that $G$ is continuous by considering its restriction to each $W_i$.
Fix $i$. For all $(z,s)\in W_i$ the entire image $H_s(V\times\{z\})$ lies in $L_i$. We consider the three possibilities.

\smallskip\noindent
\emph{If $L_i=U_0$,} all maps $f_{z,s}$ are defined. Join any two parameters in $W_i$ by a path $\lambda\mapsto(z_\lambda,s_\lambda)$ in $W_i$. Then
\[
 V\times I\longrightarrow P,\qquad
 (x,\lambda)\longmapsto r(H_{s_\lambda}(x,z_\lambda))
\]
is a homotopy between the corresponding maps. Thus either all are essential or all are nullhomotopic. In the first case $G(z,s)=\rho(H_s(x_0,z))$ throughout $W_i$. In the second case $G=q$ throughout $W_i$. Both formulas are continuous.

\smallskip\noindent
\emph{If $L_i=U_a$,} the first branch of (1), whenever it applies, gives $q$ because $\rho$ is constant at $q$ on $U_a$. The other branch also gives $q$.

\smallskip\noindent
\emph{If $L_i=U_b$,} either the image of the slice is not contained in $U_0$, or it lies in $U_0\cap U_b$. In the latter case $f_{z,s}$ is constant at $p$ because $r=p$ on $U_b$. In both cases (1) gives $G(z,s)=q$.

Thus $G$ is continuous on each member of the open cover $\{W_i\}_{i=1}^m$ of $Q\times I$. On overlaps we have restrictions of the same map (1), so $G$ is continuous everywhere.

\step{The two endpoints}
At $t=0$ we have $H_0(V\times\{y\})=V\times\{y\}\subseteq U_0$ and $f_{y,0}(x)=x$. Since this inclusion is essential, the first branch gives
\[
 G(y,0)=\rho(H_0(x_0,y))=\rho(x_0,y)=y.
\]
At $t=1$ the image is $\{a\}$ and $a\notin U_0$. The second branch gives $G(y,1)=q$. Hence $G$ contracts $Q$ to $q$ inside $Q$.
\end{proof}

\subsection*{The finite cover condition}
\noindent For $P=\E$, Proposition~\ref{obstruction} gives the first implication of Section~\ref{construction}. Allowing $x_0$ to vary yields the following necessary condition.

\begin{corollary}\label{necessary}
If $X(P,Q)$ is contractible and $Q$ is not, then $P$ admits a finite open cover by sets contractible in $P$.
\end{corollary}\begin{proof}If some point had no neighborhood contractible in $P$, Proposition~\ref{obstruction} would force $Q$ to be contractible. Thus every point has such a neighborhood. Take the interiors of these neighborhoods and extract a finite subcover by compactness.\end{proof}

For a compact metric space, the cover condition in Corollary~\ref{necessary} is equivalent to being a \emph{Dold space} \cite[Definition~2.4]{SV}. Indeed, the positive sets of a subordinate partition of unity for a numerable cover give an open refinement, from which we can take a finite subcover. Conversely, every finite open cover of a metric space is numerable.

The following proposition shows that it suffices for one of the two factors to be a Dold space.

\begin{proposition}\label{dold}
If either $P$ or $Q$ is a Dold space, then $X(P,Q)$ is a Dold space.
\end{proposition}
\begin{proof}
By symmetry suppose $Q$ is a Dold space. Choose a finite open cover $V_1,\ldots,V_k$ of $Q$ by sets contractible in $Q$. Since $Q$ is path connected, we may choose homotopies $k_i:V_i\times I\to Q$ from the inclusions to the constant map at $q$.

Keep $U_a$ and $U_b$ and replace $U_0$ by the open sets $A_i=U_0\cap\rho^{-1}(V_i)$. Since $\rho(U_0)\subseteq Q=\bigcup_i V_i$, we have $U_0=\bigcup_i A_i$. To contract $A_i$ in $X$, first lower the height on both cones from $s$ to $(1-t)s$, keeping the product fixed. These formulas agree on the bases and bring each $z\in A_i$ to $(r(z),\rho(z))$. Now follow
\[
 t\longmapsto (r(z),k_i(\rho(z),t)),\qquad
 \text{then}\qquad t\longmapsto [r(z),t]_{CP}.
\]
The two paths meet at $(r(z),q)$ and the last ends at $a$. All three stages depend continuously on $z$. Finally, $U_a$ and $U_b$ contract to their vertices by increasing the height to $1$. This gives the required finite open cover of $X$.
\end{proof}

\section{Homology and weak contractibility}\label{calc}
We use the cover of Section~\ref{obssec} to compute the effect of the two cone attachments on the fundamental group and on homology. Throughout this section $P$ and $Q$ are arbitrary pointed Peano continua. Write $X=X(P,Q)$ and denote the two coordinate inclusions by
\[
 i_P:P\to P\times Q,\quad i_P(x)=(x,q),\qquad i_Q:Q\to P\times Q,\quad i_Q(y)=(p,y).
\]

\begin{lemma}\label{hom}
The space $X$ is simply connected. For every $m\ge1$,
\[
 H_m(X)\cong
 \frac{H_m(P\times Q)}{(i_P)_*H_m(P)+(i_Q)_*H_m(Q)}.
 \tag{2}\label{quotient}
\]
\end{lemma}
\begin{proof}
Put $A=U_0$, $B=U_a\cup U_b$ and $L=A\cap B$. Recall that $A$ consists of the product and the parts of the two cones below height $3/4$. Decreasing the height linearly to zero gives a deformation retraction of $A$ onto $P\times Q$. Each of $U_a$ and $U_b$ contracts to its vertex. Their intersections with $A$ are
\[
 A\cap U_a\cong P\times(1/2,3/4),\qquad
 A\cap U_b\cong Q\times(1/2,3/4).
\]
Under the retraction of $A$, the inclusions of these two bands become $(x,s)\mapsto (x,q)$ and $(y,s)\mapsto(p,y)$, respectively.

\step{Fundamental group}First adjoin $U_a$ to $A$. Both sets and their intersection are path connected. With base points identified along the cone segment over $p$, the inclusion of $A\cap U_a$ induces the inclusion of the first factor in
\[
 \pi_1(A)\cong\pi_1(P,p)\times\pi_1(Q,q).
\]
Since $U_a$ is contractible, the van Kampen theorem \cite[\S1.2]{H} gives
\[
 \pi_1(A\cup U_a)\cong
 \frac{\pi_1(P,p)\times\pi_1(Q,q)}{\pi_1(P,p)\times\{1\}}
 \cong\pi_1(Q,q).
\]
Now adjoin $U_b$. As the two caps are disjoint,
$(A\cup U_a)\cap U_b=A\cap U_b$. The inclusion of this band induces an isomorphism onto the remaining factor $\pi_1(Q,q)$, using the cone segment over $q$ for the change of base point. A second application of van Kampen gives $\pi_1(X)=0$.

\step{The Mayer--Vietoris sequence}For homology we adjoin both caps at once. Write $M_k=H_k(A)\oplus H_k(B)$. The open cover $X=A\cup B$ gives the exact sequence \cite[\S2.2]{H}
\[
 H_m(L)\xrightarrow{\alpha_m} M_m
 \xrightarrow{\beta_m} H_m(X)
 \xrightarrow{\partial_m} H_{m-1}(L)
 \xrightarrow{\alpha_{m-1}} M_{m-1}.
\]
Here $\alpha_k$ is induced by the two inclusions of $L$, with a minus sign on the second component. To express $H_m(X)$ as a quotient of $M_m$, we first show that $\beta_m$ is surjective. By exactness it suffices to prove that $\alpha_{m-1}$ is injective.

\step{Injectivity of $\alpha_k$}Suppose $k>0$. Since $L$ is the disjoint union of the two bands and $B$ is the disjoint union of two contractible sets, we have
\[
 H_k(L)\cong H_k(P)\oplus H_k(Q),\qquad H_k(B)=0.
\]
Thus $M_k\cong H_k(P\times Q)$, and the description of the band inclusions gives
\[
 \alpha_k:H_k(P)\oplus H_k(Q)\to H_k(P\times Q),\quad \alpha_k(c,d)=(i_P)_*c+(i_Q)_*d.
\]
Let $\operatorname{pr}_P:P\times Q\to P$ and $\operatorname{pr}_Q:P\times Q\to Q$ be the coordinate projections. The composite $\operatorname{pr}_P\circ i_P$ is the identity, whereas $\operatorname{pr}_P\circ i_Q$ is constant and induces zero in positive degrees. Interchanging the factors gives the second equality below.
\[
 (\operatorname{pr}_P)_*\alpha_k(c,d)=c,\qquad
 (\operatorname{pr}_Q)_*\alpha_k(c,d)=d.
\]
Hence $\alpha_k(c,d)=0$ implies $c=d=0$.

For $m=1$ we also need injectivity of $\alpha_0$. Each of the two path components of $B$ contains exactly one path component of $L$. Hence the inclusion $L\hookrightarrow B$ induces an isomorphism $H_0(L)\to H_0(B)$. Up to sign this is the second component of $\alpha_0$, so $\alpha_0$ is injective.

\step{The quotient}For every $m\ge1$, exactness at $H_{m-1}(L)$ gives
\[
 \operatorname{im}\partial_m=\ker\alpha_{m-1}=0.
\]
Exactness at $H_m(X)$ and $M_m$ now gives, respectively,
\[
 \operatorname{im}\beta_m=\ker\partial_m=H_m(X),
 \qquad \ker\beta_m=\operatorname{im}\alpha_m.
\]
Thus $\beta_m$ is surjective. The first isomorphism theorem yields
\[
 H_m(X)\cong\frac{M_m}{\ker\beta_m}
 \cong\frac{H_m(P\times Q)}{(i_P)_*H_m(P)+(i_Q)_*H_m(Q)}.
 \qedhere
\]
\end{proof}

\begin{corollary}\label{weak}
If $Q$ is acyclic, then $X(P,Q)$ is weakly contractible for every pointed Peano continuum $P$.
\end{corollary}
\begin{proof}
Since $Q$ is acyclic, $H_0(Q)\cong\Z$ and $H_j(Q)=0$ for $j>0$. All torsion product terms in the integral K\"unneth formula vanish. For $m>0$ the only surviving tensor product gives the cross product isomorphism
\[
 H_m(P)\otimes H_0(Q)\xrightarrow{\ \cong\ }H_m(P\times Q),
 \qquad c\otimes[q]\longmapsto(i_P)_*c.
\]
Thus $(i_P)_*H_m(P)=H_m(P\times Q)$, and \eqref{quotient} gives $H_m(X)=0$.

By Lemma~\ref{hom}, $X$ is simply connected. If some homotopy group were nonzero, let $n\ge2$ be the least such degree. Then $X$ is $(n-1)$-connected, so the Hurewicz theorem \cite{H} gives $\pi_n(X)\cong H_n(X)=0$, a contradiction.
\end{proof}

\section{The three-dimensional example}\label{example}
By Proposition~\ref{obstruction} and Corollary~\ref{weak}, it suffices to choose a
connected, acyclic, noncontractible finite polyhedron $Q$ of dimension two.
Following Hatcher~\cite[Example~2.38]{H}, we take the presentation complex
associated with
\[
 \langle x,y\mid x^5y^{-3},\ y^3(xy)^{-2}\rangle .
\]
Thus two discs are attached to a bouquet of two circles by the indicated words.
Use piecewise linear attaching maps, subdividing the boundary of each disc into
one edge per letter. The adjunction can be triangulated, for example by using
triangulated mapping cylinders and coning their free ends. This gives a finite
two-dimensional polyhedron. Take the common vertex of the circles for $q$.
Figure~3 shows the two factors used in the construction of $X(\E,Q)$.

\par\noindent\begin{minipage}{\linewidth}\begin{center}
\begin{tikzpicture}[x=1cm,y=1cm]
\begin{scope}[shift={(-4.45,0)}]
\foreach \r in {1.78,1.18,.81,.56,.38,.26,.17,.11}{
 \draw[teal,line width=.85pt] ({-1.78+\r},0) circle (\r);}
\fill[ink] (-1.78,0) circle(1.7pt) node[left=2pt] {$p$};
\node at (0,-2.53) {$P=\E$ (Hawaiian earring)};
\end{scope}
\begin{scope}[shift={(2.65,0)}]
\foreach \cx/\letter in {-.61/x,.61/y}{
\draw[rust,line width=.8pt] (\cx,1.52) circle (.61);
\draw[rust,-{Stealth[length=1.8mm]}] (\cx,1.52) ++(112:.61) arc(112:81:.61);
\node at (\cx,1.52) {$\letter$};}
\fill[ink] (0,1.52) circle(1.6pt);
\node at (0,2.2) {$q$};
\foreach \d in {-1,1}{
\draw[arr] ({1.94*\d},.61) -- ({1.12*\d},1.12);}
\begin{scope}[shift={(-1.94,-.72)}]
\filldraw[fill=rust!6,draw=rust,line width=.8pt] (90.000:.96)--(45.000:.96)--(0.000:.96)--(-45.000:.96)--(-90.000:.96)--(-135.000:.96)--(-180.000:.96)--(-225.000:.96)--cycle;
\foreach \i/\lab in {0/x,1/x,2/x,3/x,4/x,5/y^{-1},6/y^{-1},7/y^{-1}}{
\coordinate (S) at ({90-360*\i/8}:.96);
\coordinate (T) at ({90-360*(\i+1)/8}:.96);
\draw[rust,-{Stealth[length=1.65mm]}] ($(S)!.28!(T)$) -- ($(S)!.62!(T)$);
\fill[ink] (S) circle(.85pt);
\node[font=\footnotesize,inner sep=0pt] at ({90-360*(\i+.5)/8}:1.23) {$\lab$};}
\fill[ink] (90:.96) circle(1.65pt);
\node[font=\footnotesize] at (0,0) {$x^5y^{-3}$};\end{scope}
\begin{scope}[shift={(1.94,-.72)}]
\filldraw[fill=rust!6,draw=rust,line width=.8pt] (90.000:.96)--(38.571:.96)--(-12.857:.96)--(-64.286:.96)--(-115.714:.96)--(-167.143:.96)--(-218.571:.96)--cycle;
\foreach \i/\lab in {0/y,1/y,2/y,3/y^{-1},4/x^{-1},5/y^{-1},6/x^{-1}}{
\coordinate (S) at ({90-360*\i/7}:.96);
\coordinate (T) at ({90-360*(\i+1)/7}:.96);
\draw[rust,-{Stealth[length=1.65mm]}] ($(S)!.28!(T)$) -- ($(S)!.62!(T)$);
\fill[ink] (S) circle(.85pt);
\node[font=\footnotesize,inner sep=0pt] at ({90-360*(\i+.5)/7}:1.23) {$\lab$};}
\fill[ink] (90:.96) circle(1.65pt);
\node[font=\footnotesize] at (0,0) {$y^3(xy)^{-2}$};\end{scope}
\node at (0,-2.53) {$Q$ (presentation complex)};
\end{scope}
\end{tikzpicture}
\end{center}
\figcap{Read each polygon clockwise from the top vertex. Inverse letters reverse the loop direction. All vertices map to $q$.}\end{minipage}\par\medskip

\begin{lemma}
The polyhedron $Q$ is acyclic and is not contractible.
\end{lemma}
\begin{proof}
The cellular chain complex is
\[
 0\longrightarrow\Z^2
 \xrightarrow{\ \left(\begin{smallmatrix}5&-2\\-3&1\end{smallmatrix}\right)\ }
 \Z^2\xrightarrow{\ 0\ }\Z\longrightarrow0.
\]
The first column is the pair of exponent sums of $x,y$ in $x^5y^{-3}$;
the second comes from $y^3(xy)^{-2}$. The determinant is $5-6=-1$.
The boundary map is thus an isomorphism, so the reduced homology of $Q$ vanishes.

To show that the fundamental group is nontrivial, use the permutations
$x=(1\ 2\ 3\ 4\ 5)$ and $y=(2\ 5\ 4)$, composed from right to left.
Then $xy=(1\ 2)(3\ 4)$, so $x^5=y^3=(xy)^2=1$.
Both relations are satisfied and $x$ is nontrivial. We obtain a nontrivial
homomorphism from $\pi_1(Q,q)$ to $A_5$.
\end{proof}

\begin{proof}[Proof of Theorem~\ref{main}]
Put $X=X(\E,Q)$. Since no neighborhood of the common point $p$ contracts in
$\E$ and $Q$ is noncontractible, Proposition~\ref{obstruction} shows that $X$
is noncontractible. Since $Q$ is acyclic, Corollary~\ref{weak} shows that $X$
is weakly contractible. The vertex stars of a triangulation of $Q$ form a
finite contractible open cover; Proposition~\ref{dold} therefore gives the
Dold property of $X$.

\step{Dimension}
The Hawaiian earring is a one-dimensional Peano continuum. Indeed, discs
centered at $p$ meet each circle in a connected set, giving local connectedness
at $p$; elsewhere the earring is locally an arc. The closed sum theorem applied
to the circles gives dimension one. The product theorem gives
$\dim(\E\times Q)\le3$. Each cone minus its vertex is a countable union of
closed truncated cones of dimension at most three. By the closed sum theorem,
including the vertices, $\dim X\le3$ \cite{Eng}.
The cone over a closed two-simplex of $Q$ is a closed three-ball in $CQ$,
so $\dim X=3$.

\step{Retractions onto finite stages}
Write $P_N=\bigcup_{n=1}^NC_n$. Let $s_N:\E\to P_N$ fix the first $N$
circles and collapse the remaining circles to $p$. It is continuous by pasting
on the two closed subsets $P_N$ and $\bigcup_{n>N}C_n$.
Define
\[
 \begin{aligned}
 R_N(x,y)&=(s_N(x),y),&
 R_N([x,t]_{C\E})&=[s_N(x),t]_{C\E},&
 R_N(z)&=z\quad(z\in CQ).
 \end{aligned}
\]
Since $s_N(p)=p$, the formulas agree on the bases. They respect cone
identifications, so the quotient and pasting properties give a continuous retraction onto the finite polyhedron $X(P_N,Q)$.
By Corollary~\ref{weak} it is weakly contractible, hence contractible by
Whitehead's theorem \cite[\S4.1]{H}. Thus each $R_N:X\to X$ is nullhomotopic.

\subsection*{Approximation up to a finite open cover}
Fix a finite open cover $\U$ of $X$. When $R_N$ moves a point, it replaces
its earring coordinate by $p$. The product coordinate $y$ or the cone height
$t$ is unchanged. We need one index $N_0$ that works for all points.

\step{One neighborhood for the whole product}
For each $y\in Q$, choose a member of $\U$ containing $(p,y)$.
It contains an open rectangle about $(p,y)$ in $\E\times Q$.
By compactness of $Q$, finitely many such rectangles $V_i\times W_i$ cover
$\{p\}\times Q$, where $p\in V_i$ and $V_i\times W_i\subseteq U_i\in\U$.
Put $V=\bigcap_i V_i$. For any $y\in Q$ there is an $i$ with $y\in W_i$, so
\[
 V\times\{y\}\subseteq V_i\times W_i\subseteq U_i.
\]

\step{The same neighborhood for the cone}
Pull the cover back to $\E\times I$ by $(x,t)\mapsto[x,t]_{C\E}$.
Applying the same rectangle argument to $\{p\}\times I$ gives a second
neighborhood of $p$. Intersect $V$ with this neighborhood. The product
inclusion still holds, and for every $t\in I$ there is a $U'_t\in\U$ with
\[
 \{[x,t]_{C\E}:x\in V\}\subseteq U'_t.
\]
Hence the same $V$ controls every product slice and every cone height (Fig.~4).

\par\noindent\begin{minipage}{\linewidth}\begin{center}
\begin{tikzpicture}[x=.99cm,y=.99cm]
\fill[teal!12] (.57,0) ellipse (1.09 and .92);
\draw[teal,dashed] (.57,0) ellipse (1.09 and .92);
\foreach \n in {1,2,3}{\draw[ink,thick] ({2.3/\n},0) circle ({2.3/\n});}
\foreach \n in {4,...,19}{\draw[rust] ({2.3/\n},0) circle ({2.3/\n});}
\fill[ink](0,0) circle(2pt) node[left]{$p$};
\fill[rust](1.15,0)circle(2pt) node[above right]{$x$};
\draw[teal] (.38,.91)--(.05,1.56)node[above]{$V$};
\draw[rust] (.57,-.58)--(.18,-1.48)node[below]{$n>3$};
\node[ink] at (2.9,.85){$C_1$};
\node[ink] at (2.3,-2.65){First three circles retained};
\foreach \h/\lab/\src/\dst/\titletext in {1.25/{U_i}/{(x,y)}/{(p,y)}/{Product: fixed $y$},-1.25/{U'_t}/{[x,t]}/{[p,t]}/{Cone: fixed $t$}}{
\begin{scope}[shift={(5.8,\h)}]
\node[ink,above] at (3.45,.65){\titletext};
\draw[teal,fill=teal!7,rounded corners=9pt] (0,-.68) rectangle (6.9,.65);
\node[teal] at (.52,.29){$\lab$};
\fill[rust](1.46,.04)circle(2pt)node[below=3pt]{$\src$};
\fill[ink](5.48,.04)circle(2pt)node[below=3pt]{$\dst$};
\draw[arr](1.63,.04)--(5.31,.04)node[midway,above]{$R_3$};
\end{scope}}
\node[ink] at (9.25,-2.65){Each box is one cover member};
\end{tikzpicture}
\end{center}
\figcap{$s_3$ collapses the circles $C_n$ with $n>3$ to $p$. Each box contains a point and its image under $R_3$.}\end{minipage}\par\medskip

\step{Choosing the circles to retain}
Since the circles shrink to $p$, choose $N_0$ such that $C_n\subseteq V$
whenever $n>N_0$. For $N\ge N_0$, every moved earring coordinate $x$ belongs
to $V$. Thus $(x,y)$ and $R_N(x,y)=(p,y)$ belong to $V\times\{y\}$, while
$[x,t]$ and $R_N([x,t])=[p,t]$ belong to the common cone slice above.
All other points, including those of $CQ$, are fixed. Therefore
\[
 \text{for every }z\in X\text{ and }N\ge N_0,\qquad
 \{z,R_N(z)\}\subseteq U\quad\text{for some }U\in\U.
\]
This proves the approximation property in Theorem~\ref{main}. Since $X$ is compact and metrizable, this condition is equivalent to uniform convergence of $R_N$ to $\id_X$.
\end{proof}

\section{A contraction when one factor is contractible}\label{factor}
The example uses two noncontractible factors. To explain why both are needed, suppose that $Q$ contracts to $q$. The natural homotopy of the product moves the base of $CP$ whenever $q$ moves during the contraction. We must therefore extend this motion over the cone.

\begin{lemma}\label{contract}
If either $P$ or $Q$ is contractible, then $X(P,Q)$ is contractible.
\end{lemma}
\begin{proof}
By symmetry suppose $Q$ is contractible. Choose a contraction
$k:Q\times I\to Q$ with $k(y,0)=y$ and $k(y,1)=q$. If necessary, append a
path of constant maps to make its endpoint $q$.

We first construct one homotopy $H:X\times I\to X$ whose initial map is
$\id_X$ and whose final image is the cone $CP$ together with the segment
$C\{q\}$ of $CQ$. Since this image is contractible, it will suffice.
We define $H_t$ on the three pieces of $X$ and check that the definitions agree.
Here $t$ denotes time and $s$ denotes cone height.

\step{1. The homotopy on $P\times Q$}
Put
\[
 H_t(x,y)=(x,k(y,t)).
\]
The first coordinate is unchanged. At time one,
$H_1(P\times Q)=P\times\{q\}$, the base of $CP$.

\step{2. The homotopy on $CQ$}
Put
\[
 H_t([y,s]_{CQ})=[k(y,t),s]_{CQ}.
\]
The vertex $b$ is fixed, since all points at $s=1$ coincide. At $s=0$,
the formula gives $(p,k(y,t))=H_t(p,y)$, so it agrees with the product
homotopy. At time one, the image is $C\{q\}$ (Fig.~5).

\par\noindent\begin{minipage}{\linewidth}\begin{center}
\begin{tikzpicture}[x=.9cm,y=.9cm]
\draw[edge,fill=teal!9](0,0)rectangle(3.1,2);
\foreach \x in {.55,1.55,2.55}{\draw[arr,teal](\x,1.65)--(\x,.2);}
\draw[teal,very thick](0,0)--(3.1,0);
\node[above]at(1.55,2){$P\times Q$};
\draw[arr](3.35,1)--(4.45,1)node[midway,above]{$H_1$};
\draw[teal,very thick](4.65,0)--(6.35,0);
\node[below]at(5.5,0){$P\times\{q\}$};
\begin{scope}[shift={(7.55,0)}]
\filldraw[edge,fill=teal!9](0,0)--(1.45,2)--(2.9,0)--cycle;
\draw[teal,very thick](1.45,0)--(1.45,2);
\foreach \yy/\dx in {.5/.85,1/.55,1.5/.23}{\draw[teal!80,->]({1.45-\dx},\yy)--(1.45,\yy);\draw[teal!80,->]({1.45+\dx},\yy)--(1.45,\yy);}
\fill[ink](1.45,2)circle(2pt)node[above]{$b$};
\node[below]at(1.45,0){$CQ$};
\draw[arr](3.1,1)--(4.25,1)node[midway,above]{$H_1$};
\draw[teal,very thick](4.7,0)--(4.7,2);
\fill[ink](4.7,2)circle(2pt)node[above]{$b$};
\node[below]at(4.7,0){$C\{q\}$};
\end{scope}
\end{tikzpicture}
\end{center}
\figcap{The same contraction of $Q$ acts on $P\times Q$ and $CQ$. Cone heights stay fixed.}\end{minipage}\par\medskip
\step{3. The homotopy on $CP$}
For each $x\in P$, the ray of $CP$ starts at $(x,q)$ and ends at $a$.
The product homotopy moves its starting point to $(x,k(q,t))$.
Therefore the formula on $CP$ must give
\[
 H_t([x,0]_{CP})=H_t(x,q)=(x,k(q,t)).
\]
To achieve this, use a lower portion of the ray to return from
$(x,k(q,t))$ to $(x,q)$ inside $\{x\}\times Q$. Use the remaining portion
to travel along the original ray to $a$ (Fig.~6).

\par\noindent\begin{minipage}{\linewidth}\begin{center}
\begin{tikzpicture}[x=1cm,y=.92cm]
\node[ink] at(1,2.95){Original ray};
\draw[ink,very thick](1,0)--(1,2.4);
\fill[ink](1,2.4)circle(2pt)node[above right]{$a$};
\fill[ink](1,0)circle(2pt)node[below]{$(x,q)$};
\node[left]at(1,1.2){$s\in I$};
\draw[arr](2.4,1.2)--(4.15,1.2)node[midway,above]{$H_t$};
\node[ink]at(7.8,2.95){Image of the ray at time $t$};
\draw[teal,very thick,-{Stealth[length=2mm]}](5.65,0)--(5.65,2.4);
\fill[ink](5.65,2.4)circle(2pt)node[above]{$a$};
\fill[ink](5.65,0)circle(2pt)node[below]{$(x,q)$};
\draw[rust,very thick,-{Stealth[length=2mm]}](10.7,0) .. controls (9.1,-.2) and (7.5,.7) .. (5.73,.025);
\fill[rust](10.7,0)circle(2pt)node[below]{$(x,k(q,t))$};
\node[teal,right]at(5.85,1.45){$t/2\le s\le1$ (in $CP$)};
\node[rust]at(8.35,.68){$0\le s\le t/2$ (in the product)};
\node[rust,right]at(10.7,.24){$s=0$};
\node[ink,left]at(5.65,.25){$s=t/2$};
\end{tikzpicture}
\end{center}
\figcap{The return path in $P\times Q$ meets the ray in $CP$ at $(x,q)$.}\end{minipage}\par\medskip

The return paths must depend continuously on $t$. We devote the interval
$0\le s\le t/2$ to them and seek a continuous map $d:T\to Q$ on
\[
 T=\{(t,s)\in I^2:0\le s\le t/2\}.
\]
The boundary values in Fig.~7 are prescribed by the starting point, the attachment
point, and the fact that the return path must be constant at time one:
\[
 d(t,0)=k(q,t),\qquad d(t,t/2)=q,\qquad d(1,s)=q.
\]

\par\noindent\begin{minipage}{\linewidth}\begin{center}
\begin{tikzpicture}[x=1cm,y=.87cm]
\fill[teal!9](0,0)--(6,2.35)--(6,4.7)--(0,4.7)--cycle;
\fill[rust!13](0,0)--(6,0)--(6,2.35)--cycle;
\draw[ink](0,0)rectangle(6,4.7);
\draw[rust,very thick](0,0)--(6,0)--(6,2.35);
\draw[teal,very thick](0,0)--(6,2.35);
\draw[ink,dashed](3.6,0)--(3.6,4.7);
\draw[rust,very thick,-{Stealth[length=2mm]}](3.6,.08)--(3.6,1.33);
\fill[rust](3.6,0)circle(1.8pt);
\fill[teal](3.6,1.41)circle(1.8pt);
\node[above]at(0,4.7){$s$};\node[left]at(0,4.7){$1$};
\node[left]at(0,0){$0$};\node[right]at(6,2.35){$1/2$};
\node[below]at(6,0){$1$};\node[right]at(6.4,0){$t$};
\node[above]at(3.6,4.7){fixed time $t_0$};
\node[teal]at(2.1,3.25){upper part in $CP$};
\node[rust]at(4.9,.65){$T$};
\node[below]at(2.9,-.12){$d(t,0)=k(q,t)$};
\path(0,0)--(6,2.35)node[pos=.32,above,sloped]{$d(t,t/2)=q$};
\node[right]at(6.25,1.1){$d(1,s)=q$};
\draw[arr](7.95,1.7)--(9.18,1.7);
\node[align=left,anchor=west]at(9.35,1.7){Each vertical segment\\in $T$ gives a path\\from $k(q,t_0)$ to $q$.};
\end{tikzpicture}
\end{center}
\figcap{Each vertical segment gives a path from $k(q,t)$ to $q$. At $t=1$ the path is constant.}\end{minipage}\par\medskip

The boundary values agree at the corners because $k(q,0)=k(q,1)=q$.
They extend over $T$ since $Q$ is contractible. Explicitly, let $c$ be the
barycenter. From a boundary point $w$ to $c$, define
$d((1-r)w+rc)=k(d(w),r)$ for $0\le r\le1$. At $c$ every value is $q$, so the
extension is continuous.
The upper interval $[t/2,1]$ is rescaled linearly onto $[0,1]$.
Combining both portions gives
\[
 \boxed{ H_t([x,s]_{CP})=
 \begin{cases}
 (x,d(t,s)),&0\le s\le t/2,\\[4pt]
 \displaystyle\left[x,\frac{s-t/2}{1-t/2}\right]_{CP},&t/2\le s\le1 .
 \end{cases} }
\]

\step{Compatibility of the definitions}
There are three things to check on $CP$.

\smallskip
\noindent\emph{At the base $s=0$.}
The first formula gives
\[
 H_t([x,0]_{CP})=(x,d(t,0))=(x,k(q,t))=H_t(x,q),
\]
so the cone and product homotopies agree.

\noindent\emph{At the common boundary $s=t/2$.}
The two formulas yield the same point:
\[
 (x,d(t,t/2))=(x,q)=[x,0]_{CP}
    =\left[x,\frac{t/2-t/2}{1-t/2}\right]_{CP}.
\]

\noindent\emph{At the vertex $s=1$.}
The second formula gives $[x,1]_{CP}=a$, independently of $x$.
Thus it respects the cone identification. The two closed regions of
$P\times I\times I$ give continuous maps agreeing on their intersection,
so they paste and descend to a continuous map on $CP\times I$.
The homotopies on the three pieces also agree on their intersections,
hence define one continuous $H:X\times I\to X$.

\step{4. The initial map and final image}
At $t=0$ the first formula applies only at the base, where it gives
$(x,q)$; the second formula gives $[x,s]_{CP}$. Both other pieces start
at their identity maps. Thus $H_0=\id_X$.
At $t=1$ the lower half of each ray is sent to $(x,q)$ and the upper
half to $[x,2s-1]_{CP}$. In particular $H_1(CP)=CP$.
Consequently
\[
 H_1(X)=(P\times\{q\})\cup CP\cup C\{q\}=CP\cup C\{q\}.
\]
As shown in Fig.~8, the segment $C\{q\}$ meets $CP$ only at $(p,q)$. Shrink it to that endpoint
while keeping $CP$ fixed, then contract $CP$ to $a$. Concatenating these
homotopies with $H$ gives a contraction of $X$.
\end{proof}

\par\noindent\begin{minipage}{\linewidth}\begin{center}
\begin{tikzpicture}[x=1cm,y=.8cm]
\foreach \dx/\seg/\cone in {0/1/1,5.6/0/1,10.1/0/0}{
\begin{scope}[shift={(\dx,0)}]
\ifnum\cone=1
 \filldraw[edge,fill=teal!10](0,0)--(1.55,2.3)--(3.15,0)--cycle;
 \node at(1.55,.85){$CP$};
 \fill[ink](1.55,2.3)circle(2pt)node[above]{$a$};
 \fill[ink](.8,0)circle(1.8pt)node[below right]{$(p,q)$};
 \ifnum\seg=1
  \draw[rust,very thick](.8,0)--(.3,-1.2)node[below]{$b$};
  \node[rust,left]at(.5,-.56){$C\{q\}$};
 \fi
\else
 \fill[ink](1.55,2.3)circle(3pt)node[above]{$a$};
\fi
\end{scope}}
\draw[arr](3.3,1.1)--(5.25,1.1)node[midway,above]{shrink segment};
\draw[arr](8.88,1.1)--(10.5,1.1)node[midway,above]{contract cone};
\end{tikzpicture}
\end{center}
\figcap{First shrink $C\{q\}$ to $(p,q)$. Then contract $CP$ to $a$.}\end{minipage}\par\medskip

\section{The dimension question}\label{dim}\begingroup\setlength{\abovedisplayskip}{5pt}\setlength{\belowdisplayskip}{5pt}\setlength{\abovedisplayshortskip}{2pt}\setlength{\belowdisplayshortskip}{3pt}
The presence of both cones imposes a restriction on the dimensions of the factors. We first recall the one-dimensional result needed below. It also follows in dimension one from Eda's classification \cite[Theorem~1.1]{Eda}.

\begin{lemma}\label{small}
Every simply connected Peano continuum of dimension at most one is contractible.
\end{lemma}
\begin{proof}
Suppose $Y$ contains a simple closed curve $J$. Since $J$ is compact, it is closed in $Y$. By the extension characterization of $\dim Y\le1$ \cite{Eng}, any homeomorphism $f:J\to S^1$ extends to a map $F:Y\to S^1$. Thus
\[
 r=f^{-1}\circ F:Y\to J,\qquad r|_J=\id_J.
\]
For the inclusion $i:J\hookrightarrow Y$ we have $r_*\circ i_*=\id$ on $\pi_1(J)$. This would embed $\Z$ in the trivial group $\pi_1(Y)$.

Hence $Y$ contains no simple closed curve. A nondegenerate Peano continuum with this property is a dendrite \cite{N}. Every dendrite is an absolute retract by Borsuk \cite[Corollary~13.5, p.~138]{Bor}. In particular it is a retract of its cone and is contractible. The one-point case is immediate.
\end{proof}

\begin{proposition}\label{minimal}
For any two pointed Peano continua $P,Q$, if $\dim X(P,Q)\le2$ and $X(P,Q)$ is weakly contractible, then $X(P,Q)$ is contractible.
\end{proposition}
\begin{proof}
The part of $CP$ of height at most $1/2$ is a closed copy of $P\times[0,1/2]$. The analogous statement holds for $CQ$. In particular both bases are finite-dimensional. The interval product theorem \cite{Eng,Mor} gives
\[
 \dim P+1=\dim(P\times I)\le2,\qquad
 \dim Q+1=\dim(Q\times I)\le2.
\]
Thus the retraction argument in Lemma~\ref{small} applies to every simple closed curve in either factor, without assuming that the factors are simply connected.

Suppose that $P$ and $Q$ contain simple closed curves $J$ and $K$, respectively. Choose retractions $r:P\to J$ and $s:Q\to K$. Their product $R=r\times s:P\times Q\to J\times K$ retracts $P\times Q$ onto the torus $J\times K$. Hence
\[
 R_*:H_2(P\times Q)\longrightarrow H_2(J\times K)\cong\Z
\]
is surjective. On the two axes the images lie in $J\times\{s(q)\}$ and $\{r(p)\}\times K$. Both circles have zero second homology, so
\[
 R_*(i_P)_*=0,\qquad R_*(i_Q)_*=0
 \quad\text{in degree two}.
\]
Consequently $R_*$ factors through the quotient in \eqref{quotient}, giving a surjection $H_2(X(P,Q))\to\Z$. This contradicts weak contractibility, which implies $H_2(X(P,Q))=0$ by Hurewicz.

At least one factor therefore contains no simple closed curve. It is a dendrite or a point, hence contractible. Lemma~\ref{contract} completes the proof.
\end{proof}

\begin{corollary}
The least dimension of a weakly contractible noncontractible space of the form $X(P,Q)$ is three. In every dimension $d\ge3$ there is a weakly contractible noncontractible Peano continuum.
\end{corollary}
\begin{proof}
The first assertion follows from Proposition~\ref{minimal} and Section~\ref{example}. For the second, let $X$ be the example of Theorem~\ref{main}. The product $X\times I^{d-3}$ is a Peano continuum of dimension $d$ by the interval product theorem \cite{Mor}. It deformation retracts onto a copy of $X$, so it has the same homotopy groups and cannot be contractible.
\end{proof}

Table~2 summarizes the dimension bounds.
\begin{center}\small
\textbf{Table 2.} Weak contractibility and dimension.\par\smallskip
\begin{tabular}{@{}lll@{}}
\toprule
Dimension & Arbitrary Peano continua & Spaces $X(P,Q)$\\
\midrule
At most one & Contractible if weakly contractible & Same conclusion\\
Two & Undecided by this argument & Contractible if weakly contractible\\
Three & Counterexample & Counterexample\\
\bottomrule
\end{tabular}
\end{center}
\noindent The dimension bound uses both embedded cones and thus applies only to this construction.

\smallskip\noindent\textbf{Question.} Is every two-dimensional weakly contractible Peano continuum contractible?

\par\endgroup
\backheading{Funding}
\FundingStatement
\backheading{Declaration of competing interest}
The author declares that he has no known competing financial interests or personal relationships that could have appeared to influence the work reported in this paper.
\backheading{Data availability}
No datasets were generated or analysed in this theoretical study. All mathematical constructions and proofs are included in the article.
\backheading{Declaration of generative AI and AI-assisted technologies in the manuscript preparation process}
The author used ChatGPT (OpenAI) to help develop the construction and proofs, search the literature, draft and revise the manuscript, and prepare TikZ diagrams. The author reviewed and edited the content and takes full responsibility for the article.
\begingroup
\renewcommand{\refname}{References}
\endgroup
\end{document}